\documentclass[11pt,reqno]{amsart}
\usepackage[letterpaper,margin=1.05in,footskip=25pt]{geometry}
\usepackage[T1]{fontenc}
\usepackage{lmodern,microtype,amssymb,tikz}
\usepackage[hidelinks]{hyperref}
\hypersetup{pdftitle={Nonuniqueness of quadrature domains}}
\numberwithin{equation}{section}
\newtheorem{theorem}{Theorem}[section]
\newtheorem{lemma}[theorem]{Lemma}
\newtheorem{proposition}[theorem]{Proposition}
\newtheorem{corollary}[theorem]{Corollary}

\theoremstyle{definition}
\newtheorem{definition}{Definition}[section]

\newtheorem{notation}[definition]{Notation}
\newtheorem{rem}[definition]{Remark}
\newtheorem{question}[definition]{Question}

\newtheorem{thmx}{Theorem}

\newcommand{\Chat}{\widehat{\mathbb{C}}}

\newcommand{\C}{\mathbb C}

\newcommand{\R}{\mathbb R}
\newcommand{\D}{\mathbb D}
\newcommand{\T}{\mathbb T}
\newcommand{\sph}{\widehat{\C}}
\newcommand{\cl}{\overline}
\newcommand{\ext}{\operatorname{ext}}
\newcommand{\re}{\operatorname{Re}}
\newcommand{\im}{\operatorname{Im}}
\newcommand{\dist}{\operatorname{dist}}
\newcommand{\eps}{\varepsilon}
\newcommand{\norm}[1]{\left\|#1\right\|}
\newcommand{\area}{\operatorname{area}}

\newcommand{\cR}{\mathcal R}
\definecolor{blueA}{HTML}{135B80}
\definecolor{redB}{HTML}{AD4527}
\title{Nonuniqueness of simply connected quadrature domains}
\author{Kirill Lazebnik and Erik Lundberg}
\thanks{The first author was partially supported by NSF grant DMS-2541258 and Simons Foundation grant SFI-MPS-TSM-00025166, and the second author was partially supported by Simons Foundation grant No. 712397.}
\date{\today}

\begin{document}
\begin{abstract} 
We construct two distinct, simply connected quadrature domains satisfying the same quadrature identity supported at a single point. This answers a uniqueness question going back to Aharonov and Shapiro (1976). Our construction also provides two distinct, solid domains whose logarithmic potentials coincide in their common exterior. This answers the well-known exterior inverse problem in potential theory in the plane. 

The idea of the proof is to first construct, guided by Hele-Shaw flow, a smooth Jordan domain $A$ whose
harmonic moments possess a symmetry that the domain itself
lacks. This produces a non-uniqueness pair for the inverse
moment problem consisting of the domain $A$ and its image $-A$ under
a half-turn about the origin. We arrange that the pair $A$, $-A$ has
connected common exterior, which allows us to approximate
the original domain by a polynomial image of the unit disk while preserving the symmetry of the moments.
\end{abstract}
\maketitle


\section{Introduction}\label{sec:intro}

\subsection{Quadrature Domains.} We first provide the definition of a quadrature domain.

\begin{definition} A bounded domain $D\subset\mathbb{C}$ is called a \emph{quadrature domain} if there are points $z_1,\dots,z_N\in D$ and
constants $c_{jk}\in\C$ such that
\begin{equation}\label{eq:qd}
 \frac1\pi\int_D h\,dA
   =\sum_{j=1}^N\sum_{k=0}^{n_j-1} c_{jk}\,h^{(k)}(z_j)
   \qquad\text{for all } h\in AL^1(D),
\end{equation}
where $AL^1(D)$ is the space of integrable analytic functions in $D$. The identity (\ref{eq:qd}) is called a \emph{quadrature identity}, and the $z_1,\dots,z_N$ together with
$c_{jk}$ the \emph{quadrature data}.
\end{definition}

The simplest example of a quadrature domain is the unit disk $\mathbb{D}:=\{z \in \mathbb{C} : |z|<1\}$, in which case the quadrature data is $z_1=0$, $c_{10}=1$. For further examples, we remark that a bounded simply connected domain $D$ is a quadrature domain if and only if the conformal map of $\mathbb{D}$ onto $D$ is a rational function
\cite{AS,GS}.

Quadrature domains turn up in a remarkable range of areas: geometric function
theory \cite{AS, LMM21, MR4381220, GM, Gr26}, the theory of hyponormal
operators \cite{MR1302653, GP17}, random normal matrices and two-dimensional
Coulomb gases \cite{MR1986427, EF05, HM13}, potential theory
\cite{Sak82, MR1094715, EL13, KL14, KL18, KL22}, and Hele-Shaw flow in fluid
mechanics \cite{R, GV06, Lun11}, together with its discrete and random
counterparts such as internal diffusion-limited aggregation and the divisible
sandpile \cite{LP09, LP10, LP17}; see \cite{GS, GP} for surveys.
More recently, the Schwarz reflection of a quadrature domain has been studied
as an anti-holomorphic dynamical system \cite{LM16, Laz21, LLMM21, LMMN25, Laz26}, and
this has grown into an active area of its own; see \cite{sabyaicmpaper} for an
overview.

We study the following fundamental question. 

\begin{question}\label{main_quest} Is a simply-connected quadrature domain uniquely determined by its quadrature data? 
\end{question}

We give a negative answer by constructing two distinct simply-connected quadrature domains with the same quadrature data supported at a single node.
Question \ref{main_quest} already appeared in the early work \cite{AS} where the authors write that Question \ref{main_quest} \emph{appears to be the most difficult in the whole present circle of ideas}. Question~\ref{main_quest} has since reappeared in a number of works
including \cite{G83}, \cite{G05}, \cite{GS}, \cite{GP}, \cite{MPT},
\cite{AHT}, \cite{GM}, \cite{Gr26} and \cite{Graven}.
The special case of a single quadrature node was posed by
Tkachev \cite{T02}; see also \cite{G14}. Interestingly, both affirmative and negative answers to
Question~\ref{main_quest} have been suggested in the literature;
 \cite{G83,G05} suggest that uniqueness should fail,
whereas the opposite conjecture is recorded in
\cite{GM,Gr26,Graven}.


Gustafsson proved uniqueness if $\sum n_j\le2$ \cite[Corollary~10.1]{G83}. In the single-node
case, Ullemar proved uniqueness within the class of domains
$f(\D)$ where $f$ is a normalized cubic polynomial with real
coefficients, univalent in a neighborhood of $\cl\D$
(see \cite[p.~56]{KT}). Quadrature domains
which are starlike with respect to a common point are uniquely determined by their quadrature data (Novikov \cite{N}; see \cite[Theorem~1.1]{AHT} for the plane). And a local uniqueness result also holds: on (suitably normalized) polynomial conformal maps the passage from the coefficients to the quadrature data is a local diffeomorphism \cite{G84,KT,T}.

On the other hand, Gustafsson also proved that uniqueness fails for multiply connected domains, and observed that an example of Sakai \cite{S} demonstrating two distinct Jordan domains with the same moments suggests that uniqueness may fail for quadrature domains as well \cite[Sec.~1 and~7]{G83}. But as Gustafsson and Putinar note \cite[Sec.~4]{GP}, it seems very difficult to carry over the techniques of \cite{S} to the quadrature setting.

Our strategy is to look for a single domain whose harmonic moments possess a symmetry which the domain itself lacks. The symmetry we use is a half-turn about the origin. Indeed, denoting the $k^{\textrm{th}}$ harmonic moment by
\[
 m_k(D):=\frac1\pi\int_D z^k\,dA(z)\qquad(k\ge0),
\]
we have $m_k(-D)=(-1)^k m_k(D)$. Thus $D$ and $-D$ have the same harmonic moments precisely when all the odd moments of $D$ vanish.

Our main result shows that this strategy can be carried out with a polynomial conformal map.

\begin{thmx}\label{thm:main}
There is a polynomial $f$, univalent in a neighborhood of $\cl\D$ and normalized by $f(0)=0$ and $f'(0)>0$, such that $f$ is not odd but all odd harmonic moments of $f(\D)$ vanish.
\end{thmx}

The domain $f(\mathbb{D})$ together with its half-turn $-f(\mathbb{D})$ give a negative answer to Question~\ref{main_quest}.

\begin{corollary}\label{cor:main}
There exist two distinct simply connected quadrature domains with analytic Jordan boundaries admitting the same quadrature formula with a single node at the origin.
\end{corollary}

\begin{proof} Let $f$ be as in Theorem~\ref{thm:main}. The normalized conformal maps onto $f(\mathbb{D})$ and $-f(\mathbb{D})$ are $f(z)$ and $-f(-z)$, respectively. Since $f$ is not odd, uniqueness of the normalized map gives $f(\mathbb{D})\ne-f(\mathbb{D})$. Nevertheless, the two domains $f(\mathbb{D})$, $-f(\mathbb{D})$ satisfy the same quadrature identity with a single node at the origin since their moments agree (see for instance Proposition~\ref{prop:poly}).
\end{proof}


\subsection{A smooth example and polynomial approximation.}
Our strategy is to first construct a smooth domain whose moments have the halfturn symmetry while the domain itself does not.  Then we approximate the smooth domain by the image of the unit disk under a polynomial conformal map.

Sakai \cite{S} and Etingof \cite[Sec.~4(A)]{E} constructed pairs of distinct Jordan domains $D_1$, $D_2$ with equal moments.  Etingof also explains how Hele-Shaw injection at the vertices gives analytic boundaries while preserving equality of the moments \cite[p.~97]{E}.  However, those examples have disconnected common exterior $\sph\setminus\cl{D_1\cup D_2}$, and moreover in those examples the Cauchy transforms of $D_1$, $D_2$ disagree on a bounded component of $\sph\setminus\cl{D_1\cup D_2}$. This presents a basic obstruction to approximating $D_1$, $D_2$ by polynomial quadrature domains $p_1(\mathbb{D})$, $p_2(\mathbb{D})$ having equal moments. Indeed, the Cauchy transforms of $p_1(\mathbb{D})$, $p_2(\mathbb{D})$ would be given by the same rational function and hence can not simultaneously approximate the Cauchy transforms of both $D_1$ and $D_2$ which disagree at a point.

It turns out that removing this obstruction is the key, and Theorem~\ref{thm:main} follows readily from the following two results of independent interest (see Subsection \ref{inversepotsubsection} below). The first provides a pair of distinct smooth Jordan domains $A$ and $-A$ with equal moments and connected common exterior; see Figure \ref{fig:cuts}.

\begin{theorem}[A Smooth Example]\label{prop:A}
There exist a smooth Jordan domain $A\subset\mathbb{C}$ containing $0$ and a disk $B$ such that
\begin{itemize}
\item[(a)] $m_k(A)=0$ for all odd $k$;
\item[(b)] $B\subset(-A)\setminus A$;
\item[(c)] $\sph\setminus\cl{A\cup(-A)}$ is connected. 
\end{itemize}
\end{theorem}

The next Theorem says that a smooth Jordan domain $A\ni0$ satisfying (a) and (c) can indeed be approximated by polynomial images of the unit disk while retaining the vanishing of odd moments.

\begin{theorem}[Polynomial Approximation]\label{prop:approx}
Let $A\subset\mathbb{C}$ be a smooth Jordan domain containing $0$ such that $\sph\setminus\cl{A\cup(-A)}$ is connected and $m_k(A)=0$ for all odd $k$. Then for each sufficiently small $t>0$, there is a normalized polynomial $g$, univalent in a
neighborhood of $\cl\D$, such that
\[
 m_k(g(\D))=0\ \text{ for all odd }k,\qquad \cl A\subset g(\D),\qquad
 \area(g(\D)\setminus A)=\pi t .
\]
\end{theorem}


Together, Theorems \ref{prop:A}, \ref{prop:approx} combine to give a short proof of Theorem \ref{thm:main}.

\begin{proof}[Proof of Theorem~\ref{thm:main}]
Let $A$ and $B$ be as in Theorem~\ref{prop:A}, let $t>0$ be so small
that $\pi t<\area(B)$ and Theorem~\ref{prop:approx} applies, and let $g$
and $G=g(\D)$ be as there. If $g$ were odd, we would have
$G=-G\supset-A\supset B$ and $B\cap A=\varnothing$, leading to
$\area(G\setminus A)\ge\area(B)>\pi t$, a contradiction. Thus $f:=g$ is not odd, and all odd moments of $f(\mathbb{D})$ vanish, as needed. 
\end{proof}

\subsection{The exterior inverse potential problem.}\label{inversepotsubsection} Although our main motivation for proving Theorem~\ref{prop:A}
was Question~\ref{main_quest}, Theorem~\ref{prop:A} also answers (in the negative) the following question of broad mathematical interest, termed the \emph{exterior inverse problem of potential theory} in the plane.

\begin{question}\label{extinverseprob} If $\Omega_1$, $\Omega_2$ are two solid domains in $\mathbb{C}$ such that the logarithmic potentials of $\Omega_1$, $\Omega_2$ agree on $\mathbb{C}\setminus(\Omega_1\cup\Omega_2)$, does it follow that $\Omega_1=\Omega_2$? 
\end{question}

Here a domain $\Omega$ is said to be \emph{solid} if $\mathbb{C}\setminus \overline{\Omega}$ is connected and $\Omega=\textrm{int}(\overline{\Omega})$. The \emph{logarithmic potential} of a domain $\Omega$ is defined to be $U_\Omega(w):=-\int_{\Omega}\ln|w-z|dA(z)$ for $w\not\in\Omega$. The following answer to Question \ref{extinverseprob} is a short consequence of Theorem \ref{prop:A}.

\begin{thmx} There exist solid, smooth Jordan domains $\Omega_1$, $\Omega_2\subset\mathbb{C}$ with $\Omega_1\not=\Omega_2$ so that the logarithmic potentials of $\Omega_1$, $\Omega_2$ agree on $\mathbb{C}\setminus(\Omega_1\cup\Omega_2)$.
\end{thmx}

\begin{proof} Set $\Omega_1:=A$, $\Omega_2:=-A$ for $A$ as in Theorem \ref{prop:A}. Expanding $\log|w-z|$ for large $|w|$, one sees that equality of the harmonic moments for $\Omega_1:=A$, $\Omega_2:=-A$ implies that the logarithmic potentials of $\Omega_1$, $\Omega_2$ agree near infinity and hence everywhere in the connected (by Theorem~\ref{prop:A}(c)) region $\mathbb{C}\setminus{\overline{\Omega_1\cup\Omega_2}}$. Since $\Omega_1\cup\Omega_2=\textrm{int}(\overline{\Omega_1\cup\Omega_2})$ holds for $\Omega_1=A$, $\Omega_2=-A$ for $A$ as in our construction, the logarithmic potentials agree on $\mathbb{C}\setminus{(\Omega_1\cup\Omega_2)}$ by continuity as well. Moreover, $\Omega_1\not=\Omega_2$ (by Theorem \ref{prop:A}(b)).
\end{proof}


Question~\ref{extinverseprob} is usually posed more generally in
$\mathbb{R}^n$, $n\geq2$ (with the Newtonian potential replacing the logarithmic potential for $n\geq3$), and goes back to a result of Novikov
\cite{N}, who proved uniqueness under the additional assumption
that $\Omega_1$, $\Omega_2$ are both starlike with respect to a
common point. For related uniqueness results see
\cite{TZ,Pr65,Pr68,Is79}, and for more recent results see
\cite{GS08,GS09} and \cite{Sj11}.

A variant of Question \ref{extinverseprob} appears already in \cite{Is79}, and the given formulation, as well as its higher-dimensional analogues,
have appeared repeatedly in the literature; see, for instance,
\cite{Z}, \cite{G05}, \cite{Sj11}
and \cite{GMNR19}. Gustafsson and Shapiro \cite{GS} also posed
Question~\ref{extinverseprob} and connected it with the uniqueness
problem for quadrature domains (Question \ref{main_quest}). In the present paper we answer
the case $n=2$. In a forthcoming paper we show how to adapt the
constructions in the proof of Theorem~\ref{prop:A} to also give a negative answer to Question \ref{extinverseprob}
in every dimension $n\geq3$, as well as a negative answer to the $(n\geq3)$-dimensional analogue of Question \ref{main_quest}.
While the proofs follow analogous geometric procedures, at the technical level they
require a different set of tools, since the complex analytic methods
used here are no longer available.

\subsection{Outline.} We give a sketch of the proof of Theorem \ref{thm:main} in Section \ref{sec:idea}. In Section \ref{sec:proof} we prove two auxiliary lemmas. We rely at various steps on an existence result for the local inverse problem of potential theory \cite{Ch76}, \cite{Ch96}, \cite{Is90}, and a short-time existence theorem for Hele-Shaw flow of Ross and Witt Nystr\"om \cite{RW}. Sections~\ref{sec:proofA} and~\ref{sec:proofapprox} are devoted to the proofs of Theorems~\ref{prop:A} and~\ref{prop:approx}, respectively. Section \ref{sec:remarks} includes some further discussion of Question \ref{main_quest} and Theorem \ref{thm:main}. 



\section{A Sketch of the Proof}\label{sec:idea}

\begin{definition}Let $E\subset\C$ be bounded and measurable, and define the \emph{Cauchy transform} (or \emph{external field}) of $E$ by 
\[
 C_E(w):=\frac1\pi\int_E\frac{dA(z)}{w-z}.
\]
\end{definition}

We first record the following standard facts about $C_E$ and $m_k(E)$ (see \cite[Lemmas 2.1–2.2]{AS} for the proofs).

\begin{proposition} Let $E\subset\C$ be bounded and measurable. Then
\begin{itemize}
\item[(C1)] $C_E$ is continuous on $\C$, holomorphic on
 $\sph\setminus\cl E$, and $C_E(w)=\sum_{k\ge0}m_k(E)\,w^{-k-1}$ for
 $|w|>\max_{\cl E}|z|$.
\item[(C2)] $C_{B(a,\rho)}(w)=\rho^2/(w-a)$ for $|w-a|\ge\rho$, where
 $B(a,\rho)$ is the disk of center $a$ and radius $\rho$.
\item[(C3)] We have $C_{-E}(w)=-C_E(-w)$ and
 $m_k(-E)=(-1)^km_k(E)$.
\item[(C4)] If $D$ is a bounded Jordan domain with $C^1$ boundary, oriented
 counterclockwise, then
 \begin{equation}\label{eq:green}
  C_D(w)=\frac1{2\pi i}\int_{\partial D}\frac{\bar z\,dz}{w-z}
  \qquad(w\in\ext D:=\sph\setminus\cl D),
 \end{equation}
 and the function $z\mapsto\bar z-C_D(z)$ is
 holomorphic in $D$.
\end{itemize}
\end{proposition}

Next we record the relationship between the harmonic moments of a polynomial quadrature domain and its quadrature data. 

\begin{proposition}\label{prop:poly} Let $f(z)$ be a polynomial of degree $n$ with $f(0)=0$, univalent in
a neighborhood of $\cl\D$, and set $D:=f(\D)$. Then $m_k(D)=0$ for $k\ge n$, and the quadrature identity for $D$ is
\begin{equation}\label{eq:one}
 \frac1\pi\int_D h\,dA=\sum_{k=0}^{n-1}m_k(D)\,\frac{h^{(k)}(0)}{k!}
 \qquad\text{for all } h\in AL^1(D).
\end{equation}
\end{proposition}

\begin{proof}
Since $f$ has a single pole of order $n$ at infinity, it follows
from \cite[Theorem~1]{AS} that $D$ admits a quadrature identity
of order $n$ supported at $f(0)=0$. Taking $h(z)=z^k$ identifies
the coefficients and proves both assertions.
\end{proof}


We now sketch the proofs of Theorems~\ref{prop:A} and~\ref{prop:approx}.

\vspace{5mm}


{
\color{cyan}

}

\subsection{Proof sketch for Theorem \ref{prop:A} (a smooth example)}
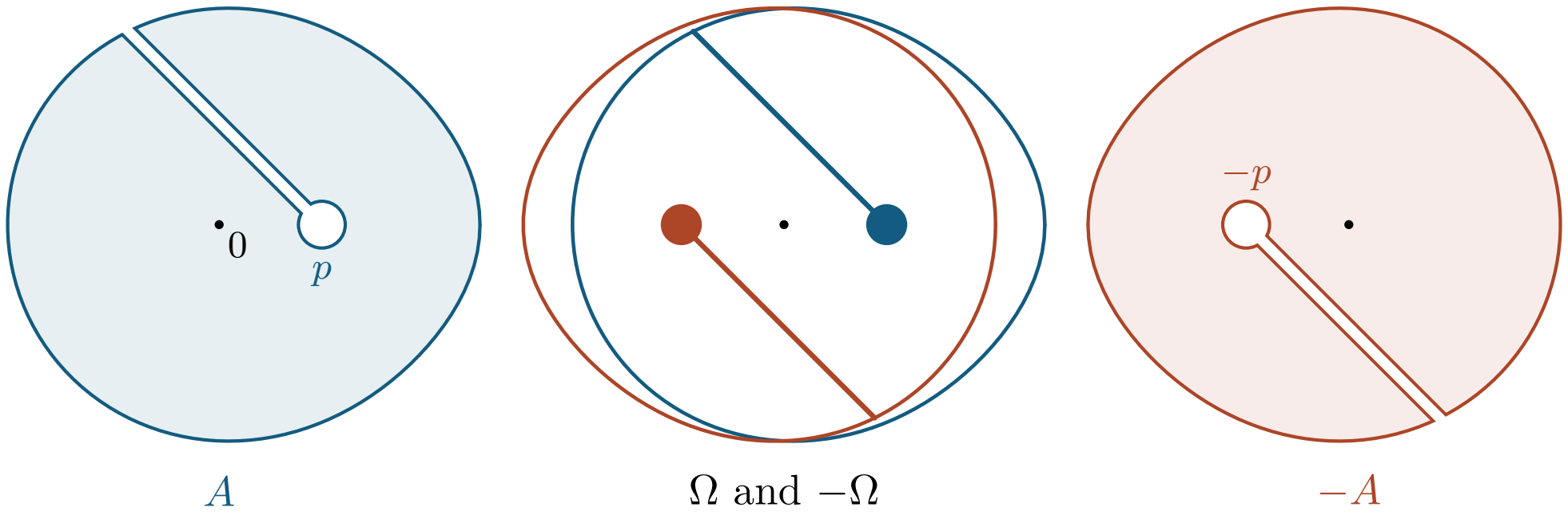
\begin{figure}[htb]
\centering
\begin{tikzpicture}[scale=1.7,line join=round,line cap=round]
\def\outerA{plot[domain=0:360,samples=120,variable=\u] ({\u}:{1.0+0.27/(5-4*cos(\u))}) -- cycle}
\def\outerB{plot[domain=0:360,samples=120,variable=\u] ({\u}:{1.0+0.27/(5+4*cos(\u))}) -- cycle}
\def\slot{(0.5,0)--(-0.4758,0.9758)}
\foreach \i/\col/\rot in {0/blueA/0,2/redB/180}{
 \begin{scope}[xshift=\i*2.75cm]
  \begin{scope}[rotate=\rot]
   \filldraw[fill=\col!10,draw=\col,line width=.8pt] \outerA;
   \begin{scope}
     \clip \outerA;
     \draw[\col,line width=3.9pt] \slot;
     \fill[\col] (0.5,0) circle (.122);
   \end{scope}
   \draw[white,line width=2.4pt] \slot;
   \fill[white] (0.5,0) circle (.106);
  \end{scope}
  \fill (0,0) circle (.022);
 \end{scope}}
\begin{scope}[xshift=2.75cm]
  \draw[blueA,line width=.85pt] \outerA;
  \draw[redB,line width=.85pt] \outerB;
  \draw[blueA,line width=1.2pt] (0.5,0)--(-0.4421,0.9421);
  \fill[blueA] (0.5,0) circle (.1);
  \draw[redB,line width=1.2pt] (-0.5,0)--(0.4421,-0.9421);
  \fill[redB] (-0.5,0) circle (.1);
  \fill (0,0) circle (.022);
\end{scope}
\node[blueA] at (0,-1.3) {\small $A$};
\node at (2.75,-1.3) {\small $\Omega$ and $-\Omega$};
\node[redB] at (5.5,-1.3) {\small $-A$};
\node[blueA] at (0.5,-.24) {\footnotesize $p$};
\node[redB] at (5.0,.24) {\footnotesize $-p$};
\node at (0.09,-.1) {\footnotesize $0$};
\end{tikzpicture}
\caption{The domain $A$ and its image under the half-turn. In the middle
picture the two outer boundaries are drawn before the cuts are made: the blue
channel reaches the blue curve at a point which lies inside the red curve,
and conversely, so each domain fills the cut of the other. The width of the
channels and the separation of the curves are exaggerated.}
\label{fig:cuts}
\end{figure}

 We consider a domain $\Omega_0:=F_\lambda(\mathbb{D})$ where $F_\lambda(z):=z+(\lambda z)/(1-z/2)$ and $\lambda>0$ is small. The domain $\Omega_0$ is a ``bulged'' version of the unit disk where the bulge extends further rightward than leftward; see Figure \ref{fig:cuts}. The external field of $\Omega_0$ satisfies 
\[ C_{\Omega_0}(z)= \frac{1+\lambda}z+\frac{r^2}{z-p}, \]
where $r>0$ and $p=F_\lambda(1/2)$.

In the language of Hele-Shaw flow, we may intuit $\sqrt{1+\lambda}\,\mathbb{D}$ as a region of fluid and $\Omega_0$ as obtained from $\sqrt{1+\lambda}\,\mathbb{D}$ by injecting a small amount of fluid at the point $p$. Naively, we would then like to cut out a small closed ball $B:=B(p,r)$ from $\Omega_0$ (this gives an odd external field $C_{\Omega_0\setminus B}$ but for a multiply-connected domain $\Omega_0\setminus B$), and then cut out a thin channel $E$ connecting $B$ to $\partial\Omega_0$ (see Figure \ref{fig:cuts}) which gives a simply-connected domain $\Omega_0\setminus (B\cup E)$, except now $C_{\Omega_0\setminus(B\cup E)}$ is no longer odd because of a $C_E$ term in $C_{\Omega_0\setminus(B\cup E)}$. 

The way we fix the non-oddness of the $C_E$ term is to first (before removing $B$ or $E$) run another Hele-Shaw flow, this time suctioning off liquid uniformly over $-E$. Here we use that the asymmetry of the bulge ensures $-E$ is compactly contained in $\Omega_0$ (even though $\partial E$ meets $\partial\Omega_0$). The new domain $\Omega$ (after suction) has external field $C_\Omega=C_{\Omega_0}-C_{-E}$. Then, after removing $B$ and $E$ from $\Omega$, one would hope to be left with the odd external field
\begin{equation}\label{hopeforthis}
\frac{1+\lambda}{z}-C_E(z)-C_{-E}(z), 
\end{equation}
which indeed is odd near infinity by (C3). The difficulty, however, is that $E$ is no longer a subset of the smaller $\Omega$, so one can not remove all of $E$ from $\Omega$. Thus $C_{\Omega\setminus(B\cup E)}$ does not quite coincide with (\ref{hopeforthis}) (the term $C_E$ is replaced by $C_{E\cap\Omega}$). One must guess in advance from what perturbed version of $-E$ to distribute suction so that the outer end of the boundary of its symmetric copy exactly lies on the boundary of $\Omega$; this is done by means of a fixed point theorem described in Section \ref{sec:proofA}.

\subsection{Proof sketch for Theorem \ref{prop:approx} (polynomial approximation)}
 We enlarge $A$ slightly by Hele-Shaw injection at the origin
(Lemma~\ref{lem:growth}), obtaining a domain $A_t$ with
analytic boundary containing $\cl A$ and having exterior
field $C_A(w)+t/w$, which is still odd near infinity.
The connectedness of the common exterior of $A$ and $-A$
allows us to extend this field to a single odd holomorphic function on the union of the two exteriors.

We approximate this function by polynomials in $1/w$ using Runge's theorem.  We then symmetrize by taking their
odd parts. Here, working on the union of the exteriors ensures that we have a good
approximation at both $w$ and $-w$ before symmetrizing.

Finally, we recover quadrature domains having exactly these
odd exterior fields (Lemma~\ref{lem:inverse}). These quadrature domains are polynomial images of the disk containing the asymmetric $\overline{A}$, and a short argument shows that they too
are asymmetric for sufficiently small $t$.



\section{Preliminary Lemmas: Small-time existence of Hele-Shaw flow, and local solvability of the inverse potential problem}\label{sec:proof}

The proof of Theorem~\ref{prop:approx} relies on the following lemma on small-time existence of Hele-Shaw flow.

\begin{lemma}[Hele-Shaw Growth]\label{lem:growth} Let $A\subset\mathbb{C}$ be a smooth Jordan domain containing $0$. For every sufficiently small
$t>0$ there is a Jordan domain $A_t$ with analytic boundary such that $\cl A\subset A_t$ and
\begin{equation}\label{eq:growth}
 C_{A_t}(w)=C_A(w)+\frac tw \emph{ for all } w\in\ext A_t.
\end{equation}
\end{lemma}

\begin{proof}
The short-time existence of Hele-Shaw flow with injection
at the origin \cite[Theorem~2.2]{RW} gives a smooth family
of Jordan domains $A_t$ with $A_0=A$ and, after rescaling
time, $m_0(A_t)=m_0(A)+t$. The outward normal velocity is strictly positive by the Hopf lemma, so that $\cl A\subset A_t$ for $t>0$.

The relation \eqref{eq:growth} between the Cauchy transforms
follows from Richardson's theorem \cite[Theorem~3.1]{RW} and (C1), initially
near infinity and then throughout $\ext A_t$ by analytic continuation.

To see that $\partial A_t$ is real analytic, observe that
the right-hand side of \eqref{eq:growth} extends holomorphically
across $\partial A_t$ since $\cl A\subset A_t$. Thus, by (C4)
and continuity,
\[
 S(w)=\bar w-C_{A_t}(w)+C_A(w)+\frac{t}{w}
\]
defines a Schwarz function for the smooth Jordan curve $\partial A_t$,
and analyticity then follows from Sakai's regularity theorem
\cite[Theorem~5.2]{Sakai}.
\end{proof}

The proofs of Theorems~\ref{prop:A} and~\ref{prop:approx} also
rely on Lemma~\ref{lem:inverse} below, a local solvability result for
the inverse potential problem due essentially to Cherednichenko
\cite{Ch76,Ch96}. This lemma also yields short-time existence
of Hele-Shaw flow with injection and/or suction for domains with analytic boundary.  We first introduce some notation needed to state the lemma.

\begin{notation} Let $\mathcal{A}(\mathbb{D})$ denote the collection of holomorphic functions $\mathbb{D}\rightarrow\mathbb{C}$. We use the usual H\"older-space notation $C^{1,1/2}(\overline{\mathbb{D}})$. We denote by 
\[ X:= \{g\in\mathcal{A}(\mathbb{D})\cap C^{1,1/2}(\overline{\mathbb{D}}) : g(0)=0 \textrm{ and } g'(0)\in\R\}. \] 
\end{notation}

\begin{rem} $X$ is a real Banach space with norm $\norm g_X:=\norm{g|_\T}_{C^{1,1/2}(\T)}$, where $\norm{g|_\T}_{C^{1,1/2}(\T)}$ is defined as the sum of $\sup_{\T}|g|$, $\sup_{\T}|\partial_\theta g|$ and the H\"older constant of exponent $\frac12$ of $\partial_\theta g|_{\mathbb{T}}$.
Since $|\partial_\theta g|=|g'|$ on $\T$, the maximum principle gives
\begin{equation}\label{eq:Xnorm}
 \sup_{\cl\D}|g|+\sup_{\cl\D}|g'|\le\norm g_X .
\end{equation}
\end{rem}

\begin{notation} We say a Jordan domain $D$ is an \emph{analytic Jordan domain} if $\partial D$ is an analytic Jordan curve. For a Jordan domain $D$ and $\kappa>0$, we let 
\[
 D_\kappa=\{w\in D:\dist(w,\partial D)\ge\kappa\}
\]
denote a shrunken $D$. We call $\kappa$ \emph{admissible} for $D$ if
$C_D|_{\ext D}$ extends to a bounded holomorphic function on $\sph\setminus D_\kappa$.
We denote this continuation by $R_D$. It is unique since $\sph\setminus D_\kappa$
is connected. In $D\setminus D_\kappa$ we distinguish $R_D$ from $C_D$,
since $\partial_{\bar w}C_D=1$ in $D$ by (C4).
\end{notation}

\begin{notation} Let $\kappa>0$. We denote by $\cR_\kappa=\cR_\kappa(D)$ the real Banach space of all bounded holomorphic
functions $R: \sph\setminus D_\kappa\rightarrow\mathbb{C}$ such that $R(\infty)=0$ and $\lim_{w\to\infty}wR(w)\in\R$, with the usual sup norm $\norm{\cdot}_\kappa$.
\end{notation}

\begin{lemma}[Prescribing the Potential]\label{lem:inverse}
Let $D_0\ni0$ be an analytic Jordan domain and let $\kappa>0$ be admissible for $D_0$. Write $R_0=R_{D_0}$. Then there exist $\delta>0$ and a $C^1$ map $\Phi: B_\delta(R_0)\subset\cR_\kappa(D_0) \longrightarrow X$ such that for each $R\in B_\delta(R_0)$:
\begin{itemize}
\item[\textup{(a)}] The map $\Phi(R)$ is the normalized conformal map onto an analytic Jordan domain $D_R:=\Phi(R)(\mathbb{D})$ satisfying $D_{R_0}=D_0$ and
\[C_{D_R}=R \text{ on }\ext D_R. \]
\item[\textup{(b)}] $(D_0)_\kappa\subset D_R$ and $\partial D_R$ lies in the $\kappa/4$-neighborhood of $\partial D_0$.
\item[\textup{(c)}] If $R$ is a polynomial in $1/w$ of degree $N$, then $\Phi(R)$
 is also a polynomial of degree $N$.
\end{itemize}
\end{lemma}

\begin{proof}[Proof of Lemma~\ref{lem:inverse}]
The local existence assertion is essentially due to Cherednichenko \cite{Ch76,Ch96}. We recall the fixed
point formulation from his proof in order to establish also
the $C^1$ dependence on the prescribed exterior field.

Let $f$ be the normalized conformal map of $\D$ onto $D_0$.
Choose $\rho\in(0,\kappa/4)$ sufficiently small that every
$g\in B_\rho(f)\subset X$ is univalent on $\cl\D$, with
nonvanishing derivative there. In particular, writing
$G=g(\D)$, we have $(D_0)_\kappa\subset G$ by Rouch\'e's theorem applied to
$f-w$ and $g-w$ for $w\in(D_0)_\kappa$, and $\partial G$
lies in the $\kappa/4$-neighborhood of $\partial D_0$.

Writing $g=f+u$, Cherednichenko's reduction of the inverse
potential problem to a fixed point problem
\cite[eqs.~(10), (19), (21)]{Ch76}, specialized to constant
density $1$, gives the following equivalent formulation
of the condition $C_G=R$ on $\ext G$:
\begin{equation}\label{eq:ch-fixed}
 u=L\left(R_0\circ f+(R_0'\circ f)u-R\circ(f+u)\right),
\end{equation}
where $L:C^{1,1/2}(\T)\to X$ is a bounded real-linear
operator depending only on $f$ (see \cite[Sec.~6]{Ch76}).
Here the auxiliary scalar correction introduced in
\cite[eq.~(19)]{Ch76} vanishes at a fixed point by
\cite[eq.~(22)]{Ch76}, since
$\lim_{w\to\infty}wR(w)$ is real.

Denote the right-hand side of \eqref{eq:ch-fixed} by $T(u,R)$.
Since the curves $(f+u)(\T)$ remain in a fixed compact subset
of $\sph\setminus (D_0)_\kappa$, Cauchy's estimates imply that
the composition map
\[
 (u,R)\longmapsto R\circ(f+u)
\]
is $C^1$ with values in $C^{1,1/2}(\T)$. Thus, $T$ is $C^1$,
and we have
\[
 T(0,R_0)=0,\qquad D_uT(0,R_0)=0.
\]
Applying the implicit function theorem to $u-T(u,R)=0$,
we obtain for some $\delta>0$ a solution $u=u(R)$ in $B_\rho(0)\subset X$ for all
$R\in B_\delta(R_0)$, with $u$ depending $C^1$ on $R$.
We set $\Phi(R)=f+u(R)$.

It remains to establish the analyticity of the boundary
and the polynomial assertion. Let $g=\Phi(R)$ and
$D_R=g(\D)$. By (C1) and (C4), there is a function $h$
holomorphic in $\D$ and continuous on $\cl\D$ such that
\begin{equation}\label{eq:ch-reflection}
 \overline{g(\zeta)}=R(g(\zeta))+h(\zeta),
 \qquad \zeta\in\T.
\end{equation}
Indeed, we may take
$h(\zeta)=\overline{g(\zeta)}-C_{D_R}(g(\zeta))$.
Since the right-hand side of \eqref{eq:ch-reflection}
is holomorphic in an interior collar of $\T$, Schwarz
reflection gives a holomorphic extension of $g$ across
$\T$. Thus $g$ is univalent in a neighborhood of $\cl\D$,
and $\partial D_R$ is analytic.

Finally, if $R$ is a polynomial in $1/w$ of degree $N$,
then $R\circ g$ is meromorphic in $\D$ with a single pole
of order $N$ at the origin. Comparing Fourier coefficients
in \eqref{eq:ch-reflection} shows that $g$ is a polynomial
of degree $N$, as desired.
\end{proof}

\section{Proof of Theorem~\ref{prop:A} (A Smooth Example)}\label{sec:proofA}

We now make precise the argument outlined in
Section~\ref{sec:idea}. Recall that the construction sketched there consisted of
two Hele-Shaw flows and two surgeries.
Starting with a disk centered at the origin, we inject at an
off-center point $p$ to obtain the bulged disk $\Omega_0$.
We then apply suction distributed uniformly over $-E$, the half-turn
of the to-be-removed channel $E$. The two surgeries consist of removing a small disk $B$ centered at $p$ and removing the
channel $E$ connecting $B$ to the outer boundary.

The delicate point is that we need to know the channel in order
to prescribe the suction, whereas the channel itself must be
fitted to the boundary resulting from the suction. This
self-consistency problem is addressed by seeking a fixed point of
a suitably defined operator $ \mathcal T$ acting on conformal maps, which we now describe.

\begin{figure}[htb]
\centering
\includegraphics[width=.94\textwidth]{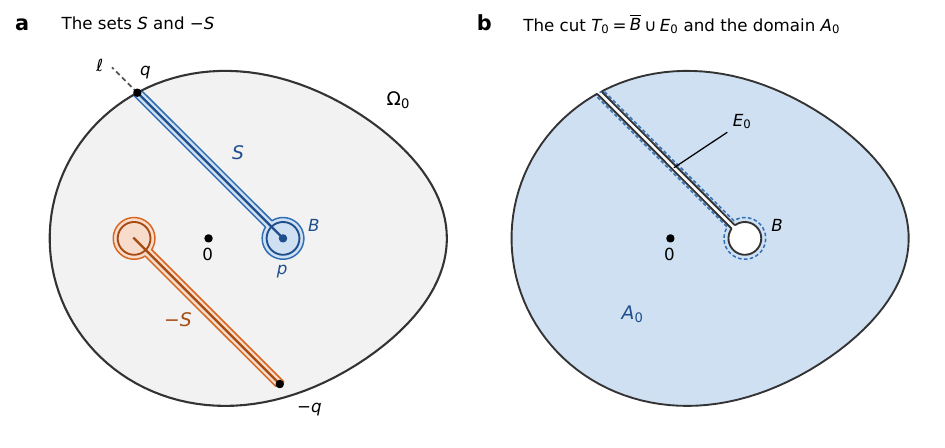}
\caption{The cut in the bulged disk (schematic; the bulge and the widths are
exaggerated). (a) The set $\Sigma$ consists of the closed disk $\cl B$ and
the segment from $p$ to the point $q$ where the ray $\ell$ leaves
$\Omega_0$. Its neighborhood $S$ (blue) and the reflected set $-S$ (orange)
are disjoint, and $-S$ lies inside $\Omega_0$ because $-q$ does. (b) The cut
$T_0=\cl B\cup E_0$ lies in $S$, whose boundary is the dashed curve, and
$A_0=\Omega_0\setminus T_0$ is a smooth Jordan domain.}
\label{fig:cut}
\end{figure}

Fix a thin channel $E_0$ in the bulged disk $\Omega_0$
connecting $B$ to $\partial\Omega_0$ (see Figure~\ref{fig:cut}).
Let $F_0:\D\to\Omega_0$ be the normalized conformal map
and let $R_0$ denote the exterior field of $\Omega_0$.
Given a trial map $F$ sufficiently close to $F_0$ in $X$,
we extend the boundary correspondence
$F_0(\zeta)\mapsto F(\zeta)$, $\zeta\in\T$, to a
diffeomorphism $H_F$ of $\cl{\Omega_0}$ onto $\cl{F(\D)}$
which fixes $\cl B$ pointwise. Thus, each trial domain
$F(\D)$ comes equipped with a channel $E=H_F(E_0)$
connecting $B$ to $\partial F(\D)$.

We now use Lemma~\ref{lem:inverse} to 
evolve $\Omega_0$ applying suction distributed uniformly over $-E = - H_F(E_0)$.
The normalized conformal map onto the resulting domain is
\[
 \mathcal T(F):=\Phi\big(R_0-C_{-H_F(E_0)}\big).
\]
At a fixed point of $\mathcal T$, the domain resulting from
the suction is precisely $F(\D)$, so that the two surgeries
leave a domain $A$ whose exterior field near infinity is
\[
 C_A(w)=\frac{1+\lambda}{w}-C_E(w)-C_{-E}(w),
\]
which is odd as desired.

An important observation is that by making the channel $E_0$
sufficiently thin, we can make both
$\|\mathcal T(F)-F_0\|_X$ and the Lipschitz constant of
$\mathcal T$ arbitrarily small on a fixed small closed ball
about $F_0$ in $X$. Thus $\mathcal T$ is a contraction mapping
of this ball into itself, giving us the desired fixed point.

The proof is organized as follows. Lemmas~\ref{lem:bulge}
and~\ref{firstinsertlem} establish the geometric properties
of the bulged disk which allow us to place the channel so
that its half-turn lies strictly inside $\Omega_0$. Lemmas~\ref{priorinsertedlemma}
and~\ref{anotherinslem} establish Lipschitz estimates for
$R\mapsto\Phi(R)$ and $F\mapsto H_F$, respectively.
Lemma~\ref{insertedlemma} shows that the required geometric
properties persist under small perturbations. Finally,
Lemma~\ref{lem:fixed} brings these ingredients together
in a contraction mapping argument.


\begin{notation} Let $\lambda>0$. We set 
\[ F_\lambda(z):=z+\frac{\lambda z}{1-z/2}, \qquad
 \Omega_\lambda:=F_\lambda(\D), \]
$p:=F_\lambda(\tfrac12)$, $r:=\big(\lambda F_\lambda'(\tfrac12)\big)^{1/2}$, and 
 \[  R_\lambda(z):=\frac{1+\lambda}z+\frac{r^2}{z-p}. \] 
\end{notation}

\begin{lemma}[The bulged disk]\label{lem:bulge} For all $\lambda>0$ sufficiently small, the following hold:
\begin{itemize}
\item[\textup{(i)}] $F_\lambda$ is conformal in neighborhood of $\cl\D$, and $\Omega_\lambda$ is convex with $\mathbb{D}\subset\Omega_\lambda$.
\item[\textup{(ii)}] The exterior field of $\Omega_\lambda$ is $R_\lambda$.
\item[\textup{(iii)}] For all $q\in\partial\Omega_\lambda$ with $\re q<0$, we have
 $-q\in\Omega_\lambda$.
\end{itemize}
\end{lemma}

\begin{proof}
(i) As $\lambda\to0$, all three functions
\[
 F_\lambda'(z)=1+\frac{\lambda}{(1-z/2)^2},\qquad
 \frac{z F_\lambda'(z)}{F_\lambda(z)}
 \qquad\text{and}\qquad
 1+\frac{z F_\lambda''(z)}{F_\lambda'(z)}
\]
tend to $1$ uniformly on the disk $\frac32\mathbb{D}$, and so for small
$\lambda$ the real parts of all three functions are positive on $\frac32\mathbb{D}$. Since $\re F_\lambda'>0$ on the convex $\frac32\mathbb{D}$, we conclude that $F_\lambda$ is injective on
$\frac32\mathbb{D}$. Moreover, the curve $F_\lambda(\T)$ is
convex since the curvature of $F_\lambda(\T)$ is
$\re(1+z F_\lambda''/F_\lambda')/|F_\lambda'|>0$. For $z=e^{i\theta}$ we have
$F_\lambda(z)/z=1+\lambda/(1-z/2)$, and a short computation gives
\begin{equation}\label{eq:modulus}
 |F_\lambda(e^{i\theta})|^2=1+\frac{2\lambda\,(1-\frac12\cos\theta)+\lambda^2}
 {\frac54-\cos\theta} .
\end{equation}
In particular $|F_\lambda|>1$ on $\T$, and since $0\in \Omega_\lambda$ we deduce that $\cl\D\subset \Omega_\lambda$.

(ii) On $\T$ we have $\bar z=1/z$ and therefore
$\cl{F_\lambda(z)}=1/z+\lambda/(z-\frac12)$. By \eqref{eq:green},
\[
 C_{\Omega_\lambda}(w)=\frac1{2\pi i}\int_\T
 \Big(\frac1z+\frac\lambda{z-\frac12}\Big)
 \frac{F_\lambda'(z)\,dz}{w-F_\lambda(z)}\qquad(w\in\ext \Omega_\lambda).
\]
The integrand is holomorphic in $\cl\D$ except for simple poles at $0$ and
$\frac12$, with residues $F_\lambda'(0)/w=(1+\lambda)/w$ and
$\lambda F_\lambda'(\frac12)/(w-F_\lambda(\frac12))=r^2/(w-p)$.

(iii) Since $F_\lambda$ has real coefficients and
$\frac{d}{d\theta}\arg F_\lambda(e^{i\theta})=\re(z F_\lambda'/F_\lambda)>0$, the function
$\theta\mapsto\arg F_\lambda(e^{i\theta})$ is an odd increasing bijection of
$[-\pi,\pi]$ onto itself; its total increase is $2\pi$, because $F_\lambda$ has
exactly one zero in $\D$. Let $q=F_\lambda(e^{i\theta})$ with $\re q<0$, and let
$q'=F_\lambda(e^{i\theta'})$ be the point of $\partial\Omega_\lambda$ on the ray from
$0$ through $-q$. Then $|\arg q'|=\pi-|\arg q|<\frac\pi2<|\arg q|$, hence
$|\theta'|<|\theta|$, that is, $\cos\theta'>\cos\theta$. The right hand side
of \eqref{eq:modulus} is an increasing function of $\cos\theta$; its
derivative with respect to $\cos\theta$ is
$(\frac34\lambda+\lambda^2)/(\frac54-\cos\theta)^2$. Therefore
$|q'|>|q|=|{-q}|$. So $-q$ lies on the segment from $0$ to $q'$, which is
contained in the convex domain $\Omega_\lambda$ except for its endpoint $q'$.
\end{proof}

\begin{notation}\label{setrestofthissection} For the rest of this section we fix a $\lambda>0$ so that Lemma~\ref{lem:bulge} holds and set 
\[ F_0:=F_\lambda, \qquad \Omega_0:=\Omega_\lambda, \qquad R_0:=R_\lambda \] 
and $B:=B(p,r)\subset\mathbb{D}$. We consider the straight ray $\ell$ emanating from $p$ in the direction $e^{3\pi i/4}$ (see Figure \ref{fig:cut}), and denote by $q$ the intersection of the ray $\ell$ with $\partial\Omega_0$. For $\gamma>0$ let
\[  S_\gamma: =\{z\in\cl{\Omega_0}:\dist\big(z,\overline{B}\cup\ell\big)\le\gamma\} \]
\end{notation}

\begin{rem} As described in Section \ref{sec:idea} and at the beginning of this section, our proof of Theorem \ref{prop:A} will proceed by finding a diffeomorphism $H$ so that the perturbed $H(\Omega_0)$ has external field $C_{H(\Omega_0)}=C_{\Omega_0}-C_{-H(E)}$, where $E$ is a thin channel in $S_\gamma$. The difficulty lies in how to prescribe $C_{H(\Omega_0)}$
in terms of $H$ itself, and the solution is a fixed point argument. Lemmas \ref{firstinsertlem}, \ref{priorinsertedlemma}, \ref{anotherinslem} \ref{insertedlemma} all prove estimates needed to guarantee the existence of such a fixed point, which is then established in Lemma \ref{lem:fixed}. Once this fixed point is shown to exist in Lemma \ref{lem:fixed}, Theorem \ref{prop:A} readily follows.

\end{rem} 


\begin{lemma}\label{firstinsertlem} The set $S_\gamma\subset\overline{\Omega_0}$ is compact, and there exists $\gamma>0$ so that $S:=S_\gamma$ satisfies
\begin{equation}\label{eq:S}
 \cl B\subset S,\qquad -S\subset\Omega_0,\qquad S\cap(-S)=\varnothing,
\end{equation}
\end{lemma}

\begin{proof} Since $\Omega_0$ is convex, $\ell$ leaves $\Omega_0$ at exactly one point $q$, and
it crosses $\partial\Omega_0$ transversally there, because the tangent of
$\partial\Omega_0$ at $q$ does not meet $\Omega_0$. Before that, $\ell$
passes through the point $ip$ of the imaginary axis, which lies in
$\D\subset\Omega_0$. Hence $\re q<0$, and by Lemma~\ref{lem:bulge}(iii)
\begin{equation}\label{eq:gap}
 -q\in\Omega_0 .
\end{equation}
Let $\Sigma$ be the union of the closed disk $\cl B$ and the segment
$[p,q]$ (Figure~\ref{fig:cut}(a)). Then
\begin{equation}\label{eq:Sigma}
 -\Sigma\subset\Omega_0\qquad\text{and}\qquad\Sigma\cap(-\Sigma)=\varnothing .
\end{equation}
Indeed, the disk $-\cl B=\cl{B(-p,r)}$ lies in $\D\subset\Omega_0$ because
$p+r<1$, and the segment $[-p,-q]$ lies in $\Omega_0$ because its endpoints
do, by \eqref{eq:gap}, and $\Omega_0$ is convex. Moreover,
$\re z+\im z=p$ for $z\in\ell$, and $\re z+\im z\ge p-\sqrt2\,r>0$ for
$z\in\cl B$. So $\Sigma$ lies in the half-plane $\re z+\im z>0$, and
$-\Sigma$ lies in the opposite half-plane. By \eqref{eq:Sigma} and
compactness, we can fix $\gamma>0$ such that $S_\gamma$ satisfies \eqref{eq:S}.
\end{proof}

\begin{notation}\label{not:kappa} We henceforth fix $\gamma>0$ small enough so that (\ref{eq:S}) holds for $S:=S_\gamma$. By Lemma \ref{firstinsertlem}, we may also henceforth fix $\kappa>0$ so that $\dist(z,\partial\Omega_0)>2\kappa$ for $z\in\{0,p\}\cup(-S)$. 
\end{notation}

\begin{rem} Lemma~\ref{lem:inverse} applies to the domain $\Omega_0$ since $R_0$ extends holomorphically to $\Chat\setminus (\Omega_0)_\kappa$, so the conclusion of Lemma~\ref{lem:inverse} gives a map $\Phi$ which we will now study. Recall also that the conclusion of Lemma~\ref{lem:inverse} provides a constant $\delta>0$.
\end{rem}

\begin{lemma}\label{priorinsertedlemma} There exists $L>0$ so that
\begin{equation}\label{eq:lip}
 \|\Phi(R)-\Phi(\widetilde R)\|_X\le L\,\|R-\widetilde R\|_\kappa
 \text{ whenever }\max\{\norm{R-R_0}_\kappa,
 \|\widetilde R-R_0\|_\kappa\}<\delta.
\end{equation}
\end{lemma}

\begin{proof} By part (a), $\Phi(R_0)$ is the normalized
conformal map of $D_{R_0}=\Omega_0$, that is, $\Phi(R_0)=F_0$. Since $\Phi$
is continuously differentiable, we may assume, after decreasing $\delta$,
that $\Phi$ is Lipschitz continuous: thus there is a constant $L$ so that (\ref{eq:lip}) holds.
\end{proof}

\begin{rem} We henceforth fix $\delta>0$ as in the proof of Lemma \ref{priorinsertedlemma}. 
\end{rem}


We now introduce the diffeomorphisms $H$ we will use to perturb $\Omega_0$.

\begin{notation} Fix a smooth function
$\chi:\cl\D\to[0,1]$ with $\chi=1$ on $\T$ and $\chi=0$ on
$F_0^{-1}(\cl B)$. For $F\in X$ we define a map
$H_F:\cl{\Omega_0}\to\C$ by
\[
 H_F\big(F_0(z)\big)=F_0(z)+\chi(z)\,\big(F(z)-F_0(z)\big)
 \qquad(z\in\cl\D).
\]
Thus $H_F$ moves the boundary point $F_0(z)$ of $\Omega_0$ to the point
$F(z)$, and fixes $0$ as well as points from $\cl B$. 
\end{notation}

\begin{lemma}\label{anotherinslem} There exists $c>0$ so that for all $F, \widetilde{F} \in X$ we have 
\begin{equation}\label{eq:HF}
 \sup_{\cl{\Omega_0}}|H_F-H_{\widetilde F}|\le\|F-\widetilde F\|_X,\qquad
 \sup_{\cl{\Omega_0}}|DH_F-DH_{\widetilde F}|\le c\,\|F-\widetilde F\|_X .
\end{equation}
\end{lemma}
\begin{proof} For $F,\widetilde F\in X$ we have
$H_F-H_{\widetilde F}
=\big(\chi\cdot(F-\widetilde F)\big)\circ F_0^{-1}$, hence (\ref{eq:HF}) follows from the maximum principle and the definition of the norm on $X$.
\end{proof}

\begin{notation} For $\beta>0$, we set $X_\beta:=\{F\in X:\norm{F-F_0}_X\le\beta\}$.
\end{notation}

\begin{lemma}\label{insertedlemma} For all $\beta>0$ small enough, the following two properties hold for every $F\in X_\beta$.
\begin{enumerate}
\item $F$ is conformal on $\mathbb{D}$ and $F'(0)>0$, the domain $F(\D)$ is starlike
 with respect to $0$, and $H_F$ is a
 diffeomorphism of class $C^1$ of $\cl{\Omega_0}$ onto $\cl{F(\D)}$ with
 $\det DH_F>0$.
\item $-H_F(S)$ is contained in $(\Omega_0)_\kappa$ and has
 distance at least $\kappa/2$ from $\sph\setminus(\Omega_0)_\kappa$.
 Moreover, $-H_F(S)$ does not meet $H_F(S)$.
\end{enumerate}
\end{lemma}

\begin{proof} To prove (1), note that $F\circ F_0^{-1}$ and $H_F$ are
$C^1$-close to the identity on $\cl{\Omega_0}$ for small $\beta$, by
\eqref{eq:Xnorm} and \eqref{eq:HF}. Since $\Omega_0$ is convex, both maps
are injective by integration along line segments, and their Jacobians are
positive. They agree on $\partial\Omega_0$, so both map $\cl{\Omega_0}$
onto $\cl{F(\D)}$. Also $F'(0)>0$ for small $\beta$. The
inequality $\re(z F'/F)>0$ on $\T$ holds for $F=F_0$ by
Lemma~\ref{lem:bulge}(i), hence for all $F\in X_\beta$ if $\beta$ is small.
It says that $\arg F(e^{i\theta})$ is an increasing function of $\theta$, so
that $\partial F(\D)$ is a curve $|w|=\varrho(\arg w)$ with $\varrho$
continuous. This proves (1).

To prove (2), take $\beta\le\kappa/2$. By the choice of $\kappa$
in Notation~\ref{not:kappa}, we have $\dist(z,\partial\Omega_0)>2\kappa$
for every $z\in -S$. By \eqref{eq:HF} with $\widetilde F=F_0$,
every point of $-H_F(S)$ lies within $\beta$ of a point of $-S$.
Thus every point of $-H_F(S)$ lies in $\Omega_0$ at distance at least
$3\kappa/2$ from $\partial\Omega_0$, and hence at distance at least
$\kappa/2$ from $\sph\setminus(\Omega_0)_\kappa$.
If in addition $2\beta<\dist(S,-S)$, then $H_F(S)$ and $-H_F(S)$
are disjoint.
\end{proof}

\begin{rem} We henceforth fix $\beta$ as in the conclusion of Lemma \ref{insertedlemma}.
\end{rem}

We are now ready to prove the existence of the desired fixed point: Conclusion (i) in the following Lemma.

\begin{lemma}\label{lem:fixed}
There exists $\eta>0$ such that for every measurable
$E_0\subset S\setminus B$ with $\area(E_0)<\eta$, there is a smooth
diffeomorphism $H$ of $\cl{\Omega_0}$ onto $\cl\Omega$, where
$\Omega:=H(\Omega_0)$ is an analytic Jordan domain starlike with
respect to $0$. The map $H$ satisfies $H(0)=0$, $H(\cl B)=\cl B$,
and the following two conditions.
\begin{itemize}
\item[\textup{(i)}] $C_\Omega=R_0-C_{-H(E_0)}$ on $\ext\Omega$.
\item[\textup{(ii)}] $-H(S)\subset\Omega$ and $-H(S)\cap H(S)=\emptyset$.
\end{itemize}
\end{lemma}

\begin{proof}  Let $E_0\subset S\setminus B$ be
as in the statement, and recall the map $\Phi$ of Lemma \ref{lem:inverse}. For $F\in X_\beta$, we set 
\begin{equation}\label{rfdefn}
 R_F:=R_0-C_{-H_F(E_0)}.
\end{equation}

By Lemma \ref{insertedlemma}(1) and a change of variable $u=-H_F(z)$, we have:
\begin{equation}\label{eq:transport}
 C_{-H_F(E_0)}(w)
:=\frac1\pi\int_{-H_F(E_0)}\frac{dA(u)}{w-u}
 =\frac1\pi\int_{E_0}\frac{\det DH_F(z)}{w+H_F(z)}\,dA(z).
\end{equation}
By Lemma \ref{insertedlemma}(2), the denominator has modulus at least $\kappa/2$ for
$w\in\sph\setminus(\Omega_0)_\kappa$ and $z\in S$. Consequently the function $R_F$ defined in (\ref{rfdefn})
belongs to $\cR_\kappa(\Omega_0)$ since $R_F$ is bounded and holomorphic on
$\sph\setminus(\Omega_0)_\kappa$, $R_F(\infty)=0$, and
$\lim_{w\to\infty}wR_F(w)=1+\lambda+r^2-\area(H_F(E_0))/\pi$ is real.
Moreover, we claim that there is a constant $c_1$ such that for all
$F,\widetilde F\in X_\beta$
\begin{equation}\label{eq:RF}
 \norm{R_F-R_0}_\kappa\le c_1\,\area(E_0),\qquad
 \|R_F-R_{\widetilde F}\|_\kappa
 \le c_1\,\area(E_0)\,\|F-\widetilde F\|_X .
\end{equation}
Indeed, the first estimate in (\ref{eq:RF}) holds because the integrand in \eqref{eq:transport} is
bounded, and the second estimate in (\ref{eq:RF}) holds because, by \eqref{eq:HF}, the integrand
changes by at most $c\,\|F-\widetilde F\|_X$ when $F$ is replaced by
$\widetilde F$.

\smallskip
Now, choose $\eta>0$ so small that
\[
 c_1\eta<\delta,\qquad Lc_1\eta\le\beta,\qquad Lc_1\eta\le\tfrac12 ,
\]
and let $\area(E_0)<\eta$. Consider the map 
\begin{equation}\label{fixedpointthismap}
\begin{aligned}
 X_\beta &\longrightarrow X_\beta \\
 F &\longmapsto \Phi(R_F).
\end{aligned}
\end{equation}
where we note that $\Phi(R_F)\in X_\beta$ by \eqref{eq:RF}. Moreover, by \eqref{eq:lip} and \eqref{eq:RF}
\[
 \norm{\Phi(R_F)-F_0}_X=\norm{\Phi(R_F)-\Phi(R_0)}_X\le\beta,\qquad
 \|\Phi(R_F)-\Phi(R_{\widetilde F})\|_X
 \le\tfrac12\|F-\widetilde F\|_X
\]
for $F,\widetilde F\in X_\beta$. Thus \eqref{fixedpointthismap} is a contraction
of the complete metric space $X_\beta$, and hence there is a unique fixed point we denote by $F$. In other words, $F$ satisfies:
\begin{equation}\label{eq:fixedpoint}
 F=\Phi\big(R_0-C_{-H_F(E_0)}\big).
\end{equation}

\smallskip
Set $H:=H_F$ and $\Omega:=H(\Omega_0)$. By Lemma~\ref{insertedlemma}(1),
$\Omega=F(\D)$ is starlike with respect to $0$ and $H$ is a $C^1$
diffeomorphism of $\cl{\Omega_0}$ onto $\cl\Omega$. By definition,
$H(0)=0$ and $H(\cl B)=\cl B$. By \eqref{eq:fixedpoint},
$F=\Phi(R_F)$, so $\Omega=D_{R_F}$. Lemma~\ref{lem:inverse}(a)
therefore gives the analyticity of $\partial\Omega$ and (i).
Since $\partial\Omega$ is analytic, $F$ extends holomorphically
to a neighborhood of $\cl\D$. Thus $H$ is smooth on $\cl{\Omega_0}$,
and so is its inverse on $\cl\Omega$ by the inverse function theorem.
Finally, Lemma~\ref{lem:inverse}(b) gives
$(\Omega_0)_\kappa\subset\Omega$, so (ii) follows from
Lemma~\ref{insertedlemma}(2).
\end{proof}

\noindent Now we will show how Theorem~\ref{prop:A} follows from Lemma \ref{lem:fixed}.

\begin{proof}[Proof of Theorem~\ref{prop:A}]
Let $\eta>0$ be given by Lemma~\ref{lem:fixed}. We first construct
a channel $E_0\subset S\setminus B$ with $\area(E_0)<\eta$ such that
\[
 A_0:=\Omega_0\setminus(\cl B\cup E_0)
\]
is a smooth Jordan domain (see Figure~\ref{fig:cut}(b)).

For $\eps>0$, let
\[
 U_\eps:=\{z\in\cl{\Omega_0}:\dist(z,\ell)\le\eps\}.
\]
Since $U_\eps$ decreases to the segment $[p,q]$ as $\eps\to0$,
we may choose $\eps>0$ sufficiently small that $2\eps<\gamma$
and $\area(U_{2\eps})<\eta$. In particular, $U_{2\eps}\subset S$
by the definition of $S$.

Consider first the straight channel
\[
 E':=(\Omega_0\setminus\cl B)\cap U_\eps
\]
connecting $\partial B$ to $\partial\Omega_0$. For $\eps$ sufficiently small, the domain $A':=\Omega_0\setminus(\cl B\cup E')$
is a Jordan domain whose boundary is smooth except at four
corners, namely the points where the two straight sides of the
channel meet $\partial B$ and $\partial\Omega_0$.

We now round off the four corners of $A'$ by removing a small
piece of $A'$ near each corner, obtaining a smooth Jordan domain
$A_0\subset A'$. We may moreover arrange that all four pieces
removed lie in $U_{2\eps}$. We enlarge the original channel $E'$
by adjoining these four pieces, that is, we set
\[
 E_0:=E'\cup(A'\setminus A_0).
\]
Thus $A_0=\Omega_0\setminus(\cl B\cup E_0)$, and since
$E_0\subset U_{2\eps}\setminus B$, we have both
$E_0\subset S\setminus B$ and $\area(E_0)<\eta$.
Moreover, $0\in A_0$ since $0\in\Omega_0\setminus S$
by \eqref{eq:S}.

Let $H$ be given by Lemma~\ref{lem:fixed} for this choice of $E_0$,
and set
\[
  \Omega:=H(\Omega_0),\qquad A:=H(A_0).
\]
Since $H$ is a smooth
diffeomorphism with $H(0)=0$, the set $A$ is a smooth Jordan domain
containing $0$. It remains to verify (a), (b) and (c).

(a) By (C2) and Lemma~\ref{lem:fixed}(i), for $w\in\ext H(\Omega_0)$
\begin{gather} \nonumber
 C_A(w)=C_{H(\Omega_0)}(w)-\frac{r^2}{w-p}-C_{H(E_0)}(w) =\frac{1+\lambda}w-C_{H(E_0)}(w)-C_{-H(E_0)}(w)= \\ \frac{1+\lambda}w-C_{H(E_0)}(w)+C_{H(E_0)}(-w), \nonumber
\end{gather}
where the last equality is (C3). This is an odd function of $w$, so by (C1)
the moments $m_k(A)$ with odd $k$ vanish.

(b) Note that $H(\cl B\cup E_0)\subset H(S)$. By Lemma~\ref{lem:fixed}(ii), the set
$-H(\cl B\cup E_0)$ is contained in $\Omega$ and does not meet $H(\cl B\cup E_0)$. Hence
$-H(\cl B\cup E_0)\subset H(\Omega_0)\setminus H(\cl B\cup E_0)=A$, that is, $H(\cl B\cup E_0)\subset-A$. In particular
$B\subset-A$, while $B\cap A=\varnothing$ by the definition of $A$.

(c) By (b), $A\cup(-A)\supset(\Omega\setminus H(\cl B\cup E_0))\cup H(\cl B\cup E_0)=H(\Omega_0)$, and by
symmetry $A\cup(-A)\supset-H(\Omega_0)$. Since $A\subset H(\Omega_0)$, we conclude that
$A\cup(-A)=H(\Omega_0)\cup-H(\Omega_0)$. By Lemma~\ref{lem:fixed}, $H(\Omega_0)$ is
starlike with respect to $0$ with a continuous radial function $\varrho$.
So $H(\Omega_0)\cup-H(\Omega_0)$ is starlike, and hence so is $A\cup(-A)$. 
\end{proof}

\section{Proof of Theorem~\ref{prop:approx} (Polynomial Approximation)}\label{sec:proofapprox}

Let $A$ be as in the statement of the theorem. We first observe that the connectedness of
\[
 \sph\setminus\cl{A\cup(-A)}=\ext A\cap\ext(-A)
\]
has two consequences. First, since the odd moments of $A$ vanish,
(C1) and (C3) show that $C_A$ and $C_{-A}$ coincide near $\infty$,
hence throughout $\ext A\cap\ext(-A)$ by the identity theorem.
They therefore define a single holomorphic function $C$ on
\[
 W=\ext A\cup\ext(-A),
\]
with $C=C_A$ on $\ext A$ and $C=C_{-A}$ on $\ext(-A)$.
By (C3), $C(-w)=-C(w)$.
Second, since both exteriors are simply connected domains in $\sph$,
their union $W$ is simply connected by van Kampen's theorem.
We will use the simple connectivity of $W$ when applying Runge's
theorem in Step~2 below.

We now proceed in four steps.

\smallskip
\emph{Step 1. Regularize the boundary by a short-time Hele-Shaw injection.}
Let $t>0$ be sufficiently small. By Lemma~\ref{lem:growth},
injection of an area $\pi t$ at the origin gives a Jordan domain
$A_t$ with analytic boundary such that
\[
 \cl A\subset A_t,\qquad
 C_{A_t}(w)=C_A(w)+\frac tw\qquad(w\in\ext A_t).
\]
Thus the exterior field of $A_t$ extends to the function
\[
 R_t(w)=C(w)+\frac tw,
\]
which is holomorphic and odd on $W$. Fix $\kappa$ with
$0<\kappa<\dist(\cl A,\partial A_t)$. Then $\cl A$ lies in the interior
of $(A_t)_\kappa$, so the closure of $\sph\setminus(A_t)_\kappa$ is a compact
subset of $\ext A$. Thus $\kappa$ is admissible for $A_t$, and the continued
exterior field of $A_t$ is the restriction of $R_t$ to $\sph\setminus(A_t)_\kappa$.

\smallskip
\emph{Step 2. Approximate the Cauchy transform by polynomials in $1/w$.}
Since $0\in A\cap(-A)$, $W$ omits a neighborhood of $0$. Thus
$\widehat W=\{1/w:w\in W\}$ is a bounded simply connected domain
containing $0$, and $\widehat R(u)=R_t(1/u)$ is holomorphic on
$\widehat W$. By Runge's theorem there are polynomials $P_j$
converging to $\widehat R$ locally uniformly on $\widehat W$.

Moreover, since $P_j'(0)\to \sigma := \widehat R'(0)$, we may
assume that $P_j'(0)=\sigma$ for every $j$, replacing $P_j(u)$ by $
 P_j(u)+\big(\sigma-P_j'(0)\big)u$
if necessary.

The reason for preserving the linear coefficient is to ensure
that the domain recovered in Step~4 has exactly the same area
as $A_t$. By (C1),
\[
 \sigma=m_0(A_t)=\frac{\area(A_t)}{\pi}=m_0(A)+t,
\]
and the symmetrization in Step~3 leaves this coefficient unchanged.

\smallskip
\emph{Step 3. Symmetrize the approximants.}
We now take the odd part of each approximant, writing
\[
 R_j(w)=\frac{P_j(1/w)-P_j(-1/w)}{2}.
\]
Here we see why we carried out the approximation on the union
of the two exteriors. In order to obtain a good approximation
at $w\in\ext A$ after symmetrizing, we need a good approximation
at both $w$ and $-w$ before symmetrizing, and $-w$ need not
belong to $\ext A$.

Since $W=-W$ and $R_t$ is odd, $R_j\to R_t$ uniformly on compact
subsets of $W$. Moreover, each $R_j$ is an odd polynomial in
$1/w$ with
\[
 \lim_{w\to\infty}wR_j(w)=\sigma\in\R.
\]
Hence $R_j\in\cR_\kappa(A_t)$ and, by the choice of $\kappa$
in Step~1,
\[
 \norm{R_j-R_t}_\kappa\longrightarrow0.
\]

\smallskip
\emph{Step 4. Recover the single-node quadrature domain.}
We apply Lemma~\ref{lem:inverse} with $D_0=A_t$ and $R_0=R_t$.
Let $\delta$ and $\Phi$ be as in that lemma. Fix $j$ sufficiently
large that $\norm{R_j-R_t}_\kappa<\delta$, and let $g=\Phi(R_j)$
and $G=g(\D)$. By parts (a) and (b) of Lemma~\ref{lem:inverse}, $g$ is the
normalized conformal map of the Jordan domain $G$, and
\[
 \cl A\subset(A_t)_\kappa\subset G,\qquad
 C_G=R_j\quad\text{on }\ext G.
\]
By part (c) of the same lemma, $g$ is a polynomial
which is univalent in a neighborhood of $\cl\D$.

By (C1), $m_k(G)$ is the coefficient of $w^{-k-1}$ in $R_j$.
Since $R_j$ is odd, $m_k(G)=0$ for every odd $k$. Finally,
$m_0(G)=\sigma=m_0(A)+t$, so that
\[
 \area(G\setminus A)=\area(G)-\area(A)=\pi t.
\]
\qed

\section{Concluding Remarks}\label{sec:remarks}

\subsection{Mirror images}
Write $D^*=\{\bar z:z\in D\}$ and $f^*(\zeta)=\cl{f(\bar\zeta)}$. For $f$ as
in Proposition~\ref{prop:poly} with $f'(0)>0$, the normalized map onto $D^*$ is $f^*$ and
$m_k(D^*)=\cl{m_k(D)}$. Thus $D$ and $D^*$ satisfy the same identity
\eqref{eq:one} if and only if all moments of $D$ are real, and $D=D^*$ if
and only if all coefficients of $f$ are real.

\begin{theorem}\label{thm:reflection}
There is a normalized polynomial $f$, univalent in a neighborhood of
$\cl\D$, with at least one nonreal coefficient, such that $m_k(f(\D))$ is
real for every $k$. Consequently $f(\D)$ and its mirror image are distinct
quadrature domains with the same quadrature identity.
\end{theorem}

\emph{Sketch of proof.} Replace $z\mapsto-z$ by $z\mapsto\bar z$ throughout.
In Theorem~\ref{prop:approx} one assumes that the moments of $A$ are real
and that $\sph\setminus\cl{A\cup A^*}$ is connected. Then $C_A$ and $C_{A^*}$
form a single function $C$ with $C(\bar w)=\cl{C(w)}$, and in Step~3 one
approximates $(\widehat R(u)-\sigma u)/u^2$ by polynomials $P_j$ and uses
$Q_j(u)=\sigma u+\frac12u^2\big(P_j(u)+P_j^*(u)\big)$, which has real
coefficients.

For the domain $A$ one hole is not enough: a single source at a point of the
upper half-plane pushes $\Omega_0$ beyond $\Omega_0^*$ in every direction of
the upper half-plane, so the channel would have to cross the real axis, where
it would meet its mirror image. We use two holes. Let
$a=\frac12e^{3\pi i/4}$, and replace $F_0$, $\Omega_0$ and $R_0$ by
\[
 F_0(\zeta)=\zeta+\frac{\lambda\zeta}{1-\bar a\zeta}
 +\frac{\lambda\zeta}{1+\bar a\zeta},\qquad\Omega_0=F_0(\D),\qquad
 R_0(w)=\frac{1+2\lambda}w+\frac s{w-b}+\frac s{w+b},
\]
where $b=(1+\frac{32}{15}\lambda)\,a$ and
$s=\lambda(1+\frac{544}{225}\lambda)$. As in Lemma~\ref{lem:bulge}, $R_0$ is
the exterior field of $\Omega_0$.
Here $|F_0(e^{i\theta})|^2=|1+2\lambda/(1-\frac i4e^{2i\theta})|^2$ is a
strictly decreasing function of $\sin2\theta$, so for small $\lambda$ the
domain $\Omega_0$ lies strictly inside $\Omega_0^*$ in the directions of the
open first and third quadrants, away from the axes. Remove the disks
$B(\pm b,\sqrt s)$ and cut two channels, along the segments from $b$ towards
$e^{i\pi/3}$ and from $-b$ towards $e^{19\pi i/18}$. They leave $\Omega_0$
at arguments close to $60^\circ$ and $190^\circ$, so their mirror images end
inside $\Omega_0$. For $\lambda=0$ the two segments and their mirror images
are four pairwise disjoint segments in $\cl\D$, at mutual distances at least
$0.094$. By continuity, the two disks, the two segments and their mirror
images are pairwise disjoint for all sufficiently small $\lambda$. The margin
is small, because the mirror image of the second segment passes between the
disk $B(b,\sqrt s)$ and the real axis: numerically one needs
$\lambda<0.0097$, and for $\lambda=0.005$ the smallest gap is about $0.026$.
Moving the cuts
with the boundary as in Lemma~\ref{lem:fixed}, and solving
$F=\Phi(R_0-C_{E^*})$, where $E$ is the transported pair of channels, gives a
smooth Jordan domain $A$ whose field
$(1+2\lambda)/w-C_E(w)-C_{E^*}(w)$ outside $\Omega$ takes conjugate values at
conjugate points. So all moments of $A$ are real, $B(b,\sqrt s)\subset
A^*\setminus A$, and $A\cup A^*=\Omega\cup\Omega^*$ is starlike.

\subsection{Point evaluations}
The identity in Corollary~\ref{cor:main} involves derivatives at a single node. A
perturbation replaces them by a collection of simple quadrature nodes.

\begin{corollary}\label{cor:points}
There are a Jordan domain $G$ with analytic boundary such that $G\ne-G$,
points $z_1,\dots,z_N\in G\cap(-G)$ and numbers $c_1,\dots,c_N\in\C$ such
that
\[
 \frac1\pi\int_{\pm G} h\,dA=\sum_{j=1}^Nc_j\,h(z_j)
\]
for all integrable analytic functions $h$ on $\pm G$.
\end{corollary}

\begin{proof}
Let $f$ be as in Theorem~\ref{thm:main}, let $D=f(\D)$, and let $n$ be the
degree of $f$. As noted in the proof of Proposition~\ref{prop:poly}, the
quadrature identity for $D$ has order $n$, so $m_{n-1}(D)\ne0$. Since the
odd moments of $D$ vanish, $n$ is odd; write $n=2m+1$. The continued exterior
field of $D$ is
$R_D(w)=P(w)/w^n$, where $P(w)=\sum_{k<n}m_k(D)\,w^{n-1-k}$ is an even
polynomial with $P(0)=m_{n-1}(D)\ne0$. Fix $\kappa<\dist(0,\partial D)$, and
for small $\sigma>0$ put
\[
 R_\sigma(w)=\frac{P(w)}{w\prod_{l=1}^m(w^2-l^2\sigma^2)} .
\]
This function is odd, its poles $0,\pm\sigma,\dots,\pm m\sigma$ are simple
and lie in the interior of $D_\kappa$, and $\lim wR_\sigma(w)=m_0(D)$. So
$R_\sigma\in\cR_\kappa(D)$, and $\norm{R_\sigma-R_D}_\kappa\to0$ as
$\sigma\to0$. By Lemma~\ref{lem:inverse}, for small $\sigma$ there is a
Jordan domain $G\supset D_\kappa$ with analytic boundary and with
$C_G=R_\sigma$ on $\ext G$, namely the domain whose normalized conformal map
is $\Phi(R_\sigma)$. Since $R_\sigma$ is odd, (C3) gives
$C_{-G}=R_\sigma$ on $\ext(-G)$. The poles of $R_\sigma$ lie in $G$, and
since they form a symmetric set, they lie in $G\cap(-G)$. As $\sigma\to0$,
the conformal map $\Phi(R_\sigma)$ tends to $f$ in $X$, because $\Phi$ is
continuous. So $G\ne-G$ for small $\sigma$, because $f$ is not odd. For $h$
holomorphic in a neighborhood of $\cl G$, Cauchy's formula on a curve
$\Gamma$ in $\ext G$ close to $\partial G$ and Fubini's theorem give
\[
 \frac1\pi\int_Gh\,dA=\frac1{2\pi i}\int_\Gamma h(w)\,C_G(w)\,dw
 =\sum_a\big(\operatorname{Res}_{w=a}R_\sigma\big)\,h(a),
\]
where $a$ runs over the poles of $R_\sigma$. This extends to all
$h\in AL^1(G)$ by density of polynomials. The same holds
for $-G$.
\end{proof}

The weights $c_j$ need not be real. In the setting of
Theorem~\ref{thm:reflection} the same argument, with simple real poles near
$0$, gives real weights.

\subsection{Further comments}\label{sec:comments}
(1) \emph{Starlikeness.} As mentioned in the introduction, domains which are starlike
with respect to a common point are determined by their exterior fields
(Novikov \cite{N}, see \cite[Theorem~1.1]{AHT} for the plane).  For domains with smooth
boundaries, Prilepko \cite[Theorem~1]{Pr65} obtained a uniqueness
result under the weaker
assumption that the \emph{intersection} of the two domains is
starlike. Starlikeness of the \emph{union}, however, does not suffice,
as illustrated by the domains $A$ and $-A$ constructed in the proof
of Theorem~\ref{prop:A}.

(2) \emph{Local uniqueness.} Gustafsson \cite{G84} proved that the moment
map on normalized polynomials of fixed degree is locally invertible wherever
the derivative of the polynomial has no zeros in $\cl\D$. See also the
Jacobian formulas of Kuznetsova and Tkachev \cite{KT} and Tkachev \cite{T}.
Thus, near an odd polynomial in this class, the vanishing of the odd
moments forces the polynomial to be odd. Indeed, $f(z)$ and $-f(-z)$ then
have the same moments and lie in the same neighborhood of injectivity.

(3) \emph{More than two domains.} For $N\ge2$ and $\omega=e^{2\pi i/N}$ the
method gives $N$ distinct rotations $\omega^jD$ of one polynomial domain with
the same quadrature identity ($m_k=0$ unless $N$ divides $k$). One uses the
same $\Omega_0$, a channel from $p$ which turns around the origin and leaves
$\Omega_0$ radially at the point of the negative real axis, where the radial
function is smallest, and subtracts $\sum_{j=1}^{N-1}C_{\omega^jE}$ instead
of $C_{-E}$. As at the start of the proof of Theorem~\ref{prop:approx}, the
fields of the $N$ domains $\omega^jA$ are glued one after the other. We omit
the details.

(4) \emph{A conjecture of Graven and Makarov.}
In \cite[Sec.~1.3]{GM} it is conjectured that simply connected
quadrature domains are uniquely determined by their quadrature
function modulo conformal radius. Observe that the two domains
in the proof of Corollary~\ref{cor:main} have the same conformal
radius $f'(0)$ at their common node. Thus, in the bounded case,
even prescribing the conformal radius does not restore uniqueness.

\medskip
\noindent\textbf{Use of artificial intelligence.}
We made extensive use of OpenAI's ChatGPT and Anthropic's
Claude in the course of this investigation. Both models, as well as both human authors,
contributed substantial ideas to the proofs and in the process of
drafting and revising the manuscript. We now give a short account of where the main ideas originated. 

We proposed the idea of narrowing the search for a candidate $A$ by looking for a single domain whose harmonic moments possess a symmetry which the domain itself lacks (then the single special domain forces the desired pair of domains). The symmetry we had in mind
was reflection in the real axis. We also proposed the idea to subsequently obtain a quadrature domain with the same symmetry of the moments using polynomial approximation of a
smooth example, while imposing that the symmetry of the moments be preserved.

In light of the obstruction to using Etingof's strategy to construct the initial domain, we proposed to
modify Etingof's construction by combining Hele-Shaw injection
and suction while passing through a triply
connected domain and then restoring simple connectivity in a way that leads to the union with the reflected domain having connected complement.

The first successful construction, developed with ChatGPT, indeed passed through a triply connected example using a combination of Hele-Shaw flow and surgery involving cutting out two thin channels.
ChatGPT supplied the key insight (and technical implementation using a fixed point problem) of using Hele-Shaw suction distributed along a reflection of each of the to-be-removed channels.

Claude subsequently suggested aiming for half-turn symmetry
of the moments in place of reflectional symmetry, so that the 
condition that all moments be real is replaced by the
condition that the odd moments vanish. This simplified the
geometry of the construction, where a single hole and channel are sufficient.

We take full responsibility for the contents of the manuscript.

\end{document}